\documentclass[12pt,reqno]{amsart} 

\usepackage{mathrsfs,amsfonts,amsthm,amsmath,amssymb} 

\numberwithin{equation}{section}                      

\usepackage{fancyhdr}     
\usepackage{microtype}    
\usepackage{ragged2e}     
\usepackage{setspace}     
\usepackage{lmodern}	      
\usepackage{fontspec}     

\usepackage{indentfirst}  
\usepackage{verbatim}     
\usepackage{fix-cm}       

\usepackage{booktabs}    
\usepackage{longtable}   
\usepackage{tabularx}    
\usepackage{array}       
\usepackage{enumitem}    

\usepackage[dvipsnames]{xcolor} 

\usepackage[hyperindex, pdfencoding = auto, psdextra, bookmarksdepth = 4]{hyperref}  
\hypersetup{
    bookmarksopen      = true,
    bookmarksopenlevel = 1,
    bookmarksnumbered  = true,
    pdftitle    = {},
    pdfauthor   = {},
    linktoc     = page,
    anchorcolor = green,
    colorlinks  = true,        
    linkcolor   = black,
    citecolor   = blue,
    filecolor   = blue,
    urlcolor    = magenta,
}

\usepackage{lineno}                 
\usepackage[capitalise, noabbrev, nameinlink]{cleveref}    

\setlist{itemsep=0.25em, topsep=0.4em}
\theoremstyle{plain}

\newtheorem{theorem}{Theorem}[section]
\newtheorem{lemma}[theorem]{Lemma}

\newtheorem{corollary}[theorem]{Corollary}

\theoremstyle{definition}   

\newtheorem{remark}[theorem]{Remark}

\usepackage[square,numbers,sort&compress]{natbib}  

\usepackage{graphics}
\usepackage{graphicx}   
\graphicspath{{images/}} 
\usepackage{subfig}     
\usepackage{rotating}

\makeatletter
    \def\subsection{\@startsection{subsection}{2}%
    \z@{.5\linespacing\@plus.7\linespacing}{.3\linespacing}%
    {\normalfont\bfseries}}
\makeatother 

\makeatletter                                         
    \newcommand{\LeftEqNo}{\let\veqno\@@leqno}        
\makeatother

\begin{document}
\raggedbottom

\vspace{-2cm}

\title[Herrero's conjecture and nilpotent approximation]
{Herrero's conjecture and the distance from
self-adjoint matrices to nilpotents}

\author{Shanshan Yang}
\address{Shanshan Yang, School of Mathematical Sciences, Dalian University of Technology, Dalian, 116024, China}
\email{yss@mail.dlut.edu.cn}



\begin{abstract}
Let $\mathcal H$ be a nonzero complex Hilbert space and $m$ be a positive integer. For $A,T\in\mathcal B(\mathcal H)$ with $T^m=0$,
we prove that
\mbox{$\|A\|^2\leqslant m\|A-T\|^2+(m-1)\eta(A)$},
where $\eta(A)=\|(AA^*-A^*A)_+\|$.
For hyponormal $A$, this gives $\|A-T\|\geqslant\|A\|/\sqrt m$.
As an application, we prove Herrero's Conjecture~2.29 with
the optimal constant $C=1$. We also obtain an exact formula for
the minimum of $\|A-T\|$ over all $A,T\in\mathcal B(\mathcal H)$
with $A=A^*$, $\|A\|=1$, and $T^m=0$. 
\end{abstract}

\maketitle

\section{Introduction}

In 1970, Halmos \cite[Problem~7]{Halmos} asked
whether every quasinilpotent operator on a separable
infinite-dimensional Hilbert space is a norm limit of nilpotent
operators. Apostol and Voiculescu \cite{AV} and, independently,
Herrero \cite{HerreroToward} answered this question affirmatively.
More generally, Halmos asked for a characterization of the
norm closure of the set of nilpotent operators.
Herrero \cite[Theorem~7]{HerreroNormal} proved that a normal operator
belongs to this closure if and only if its spectrum is connected
and contains the origin. Apostol, Foia\c{s}, and Voiculescu
\cite[Theorem~2.7]{AFV} settled the general case.

For operators on such a space, Apostol and Salinas
\cite[Theorem~3.5]{ApostolSalinas} proved that the distance
from an operator to the set of nilpotent operators is at most
its spectral radius. In these results the orders of nilpotency
of the approximating operators are unrestricted. We seek a
lower bound for the distance from a normal operator to the
set of nilpotent operators of order at most $m$.

Throughout this paper, $\mathcal H$ denotes a nonzero complex
Hilbert space and $\mathcal B(\mathcal H)$ denotes the algebra
of bounded linear operators on $\mathcal H$. All distances
are taken in the operator norm. We denote by $\mathcal N(\mathcal H)$ the set of nilpotent
operators on $\mathcal H$ and, for each positive integer $m$,
by $\mathcal N_m(\mathcal H)$ the set of all
$T\in\mathcal B(\mathcal H)$ satisfying $T^m=0$.

Herrero \cite[Proposition~2.28]{Herrero} constructed a normal
operator $N$ on $\ell^2$ whose spectrum is the closed unit disk.
For every positive integer $m$, the distance from $N$ to
$\mathcal N_m(\ell^2)$ is less than $\frac{5}{2}\sqrt{\pi/m}$.
He also showed that for each positive integer $d$ there exists
a normal $d\times d$ matrix $N_d$ of norm one whose distance
to $\mathcal N(\mathbb C^d)$ is less than $\frac{5}{2}\sqrt{\pi/d}$.

For each fixed $d$, the set of normal $d\times d$ matrices
of norm one is compact and disjoint from the closed set
$\mathcal N(\mathbb C^d)$. Hence the distance between these
two sets is positive. In view of Herrero's examples, it is
natural to ask whether this distance admits a lower bound
of order $d^{-1/2}$. Herrero
\cite[Conjecture~2.29]{Herrero} conjectured that there exists
a constant $C>0$, independent of $d$, such that
\begin{equation*}
    \operatorname{dist}\bigl(N,\mathcal N(\mathbb C^d)\bigr)
    \geqslant\frac{C}{\sqrt d}
\end{equation*}
for every positive integer $d$ and every normal matrix
$N\in M_d(\mathbb C)$ of norm one.
Herrero \cite[Proposition~2.30]{Herrero} proved that if
$N$ is positive, then the inequality is strict for $C=1/2$.

We prove Herrero's conjecture with the optimal constant
$C=1$. This follows from a more general estimate for the
distance from an arbitrary operator $A\in\mathcal B(\mathcal H)$
to $\mathcal N_m(\mathcal H)$. To state our result, let
\begin{equation*}
    \eta(A)=\|(AA^*-A^*A)_+\|,
\end{equation*}
where $D_+=(|D|+D)/2$ denotes the positive part of a
self-adjoint operator $D$. Note that $\eta(A)=0$ if and
only if $A$ is hyponormal.

\begin{theorem}\label{thm:main}
Let $m$ be a positive integer. If $A,T\in\mathcal B(\mathcal H)$
and $T^m=0$, then
\begin{equation*}
    \|A\|^2\leqslant m\|A-T\|^2+(m-1)\eta(A).
\end{equation*}
If $2\leqslant m\leqslant\dim\mathcal H$, the coefficients
$m$ and $m-1$ are individually optimal.
\end{theorem}

In particular, if $A$ is hyponormal, then
\begin{equation*}
    \operatorname{dist}\bigl(A,\mathcal N_m(\mathcal H)\bigr)
    \geqslant\frac{\|A\|}{\sqrt m}.
\end{equation*}
Since every nilpotent $d\times d$ matrix has order at most
$d$, taking $m=d$ yields Herrero's conjecture with $C=1$.
Equality holds for a rank-one
projection in $M_2(\mathbb C)$ (see Corollary~\ref{cor:herrero} for details).

Hedlund \cite[Section~1]{Hedlund} studied the minimum distance
between nonzero projections and nilpotent matrices of a given size.
 MacDonald \cite[Theorem~1]{MacDonald} proved that the
distance from a rank-one projection in $M_d(\mathbb C)$
to $\mathcal N(\mathbb C^d)$ is
$\frac12\sec\frac{\pi}{d+2}$.
Mori \cite[Theorem~4]{Mori} showed that this is the
minimum distance among all nonzero projections in
$M_d(\mathbb C)$.
Thus the minimum over all nonzero projections tends to $1/2$ as $d\to\infty$. More generally, Izumi and
Mori \cite[Theorem~3]{IzumiMori} determined the distance from
an arbitrary nonzero projection in a finite factor to the
set of nilpotent elements.

We next study the distance from self-adjoint matrices of
norm one to the set of nilpotent matrices. For positive
integers $m$ and $d$, set
\begin{equation*}
    C_m^{\mathrm{sa}}(d)
    =\inf\bigl\{\|A-T\|: A,T\in M_d(\mathbb C),\
    A=A^*,\ \|A\|=1,\ T^m=0\bigr\}.
\end{equation*}
Let $\mathcal K$ be an infinite-dimensional complex
Hilbert space. We define
\begin{equation*}
    C_m^{\mathrm{sa}}
    =\inf\bigl\{\|A-T\|: A,T\in\mathcal B(\mathcal K),\
    A=A^*,\ \|A\|=1,\ T^m=0\bigr\}.
\end{equation*}
The constant $C_m^{\mathrm{sa}}$ is independent of the
choice of $\mathcal K$ (see Lemma~\ref{lem:real-reduction} for details).

When $d=m$, the condition $T^m=0$ is equivalent to
nilpotency. As noted by Herrero \cite{Herrero},
the lower bound in \cite[Corollary~A1.12]{AFHV}
and the upper bound in \cite[Corollary~6.1]{HerreroQD}
show that $C_m^{\mathrm{sa}}(m)$ is of order $1/\ln m$.
The upper bound remains valid when the infimum is restricted
to positive matrices of norm one.
Hadwin \cite[Corollary]{Hadwin} subsequently
determined the precise asymptotic behavior of
$C_m^{\mathrm{sa}}(m)$ by proving that
\begin{equation*}
    \lim_{m\to\infty}(\ln m)C_m^{\mathrm{sa}}(m)
    =\frac{\pi}{2}.
\end{equation*}

Our second theorem determines the exact values of $C_m^{\mathrm{sa}}(d)$
and $C_m^{\mathrm{sa}}$.

\begin{theorem}\label{thm:sa}
Let $m$ and $d$ be positive integers and set
$r=\min\{m,d\}$. Then
\begin{enumerate}[label=\textup{(\roman*)},leftmargin=2.5em]
    \item $C_m^{\mathrm{sa}}(d)=C_r^{\mathrm{sa}}$.
    \item $\displaystyle C_m^{\mathrm{sa}}(m)
    =\frac{m}{\displaystyle\sum_{k=1}^m
    \cot\frac{(2k-1)\pi}{4m}}.$
\end{enumerate}
\end{theorem}
Moreover, both infima in~\textup{(i)} are attained by
extending the same pair of real $r\times r$ matrices
$A_0$ and $T_0$ by zero to $\mathbb C^d$ and $\mathcal{K}$,
respectively, where $A_0$ is symmetric and $T_0$ is
strictly upper triangular (see Lemma~\ref{lem:real-reduction} for details).

The formula in Theorem~\ref{thm:sa}(ii) is related to
the best constant in an inequality of Kahan \cite{KahanReal}.
For each positive integer $n$, let $\gamma_n$ be the
smallest nonnegative constant such that
\begin{equation*}
    \|Z-Z^*\|\leqslant\gamma_n\|Z+Z^*\|
\end{equation*}
for every $Z\in M_n(\mathbb C)$ with real spectrum.
Kahan proved that $\gamma_n\leqslant\log_2 n+0.038$.
Pokrzywa \cite{Pokrzywa} subsequently determined the
exact value of $\gamma_n$ (see also \cite[(3.2)]{Mathias}).

For $m\geqslant2$, the construction of Mathias
\cite{Mathias} and Kahan's inequality yield
\begin{equation*}
    \gamma_m\leqslant\bigl(C_m^{\mathrm{sa}}(m)\bigr)^{-1}
    \leqslant1+\gamma_m.
\end{equation*}
In fact, by Theorem~\ref{thm:sa}(ii) and Pokrzywa's formula, we have $\bigl(C_m^{\mathrm{sa}}(m)\bigr)^{-1}=\gamma_{2m}$
for every positive integer $m$ (see Remark~\ref{rem:schur} for details).

In Section~\ref{sec:chains}, we prove Theorem~\ref{thm:main} and deduce Herrero's conjecture with the optimal constant $C=1$. 
In Section~\ref{sec:selfadjoint}, we prove Theorem~\ref{thm:sa} and discuss its connection with Kahan's inequality. 
Finally, in Remark~\ref{rem:cstar}, we extend both theorems to arbitrary nonzero $C^*$-algebras.

\section{Projection chains and the self-commutator}\label{sec:chains}

For the use of projection chains in nilpotent approximation, see
\cite[Section~2]{Mori} and \cite[Lemmas~4 and~5]{IzumiMori}.
To prove Theorem~\ref{thm:main}, we consider the projections
onto the kernels of successive powers of $T$.
We first establish an estimate for an arbitrary finite
increasing chain of projections.

\begin{lemma}\label{lem:chain}
Let $A\in\mathcal B(\mathcal H)$ and let
$0=P_0\leqslant P_1\leqslant\cdots\leqslant P_m=I$ be a chain
of projections. For $1\leqslant k\leqslant m$,
\begin{equation*}
\|AP_k\|^2\leqslant\sum_{j=1}^k\|(I-P_{j-1})AP_j\|^2
+(k-1)\eta(A).
\end{equation*}
\end{lemma}

\begin{proof}
By definition, $AA^*\leqslant A^*A+\eta(A)I$. Hence for
every projection $P$, we have
\begin{equation*}
\|PA\|^2=\|PAA^*P\|
\leqslant\|PA^*AP\|+\eta(A)=\|AP\|^2+\eta(A).
\end{equation*}
For $2\leqslant j\leqslant m$, the operators $P_{j-1}AP_j$
and $(I-P_{j-1})AP_j$ have orthogonal ranges. Thus
\begin{equation*}
    \begin{aligned}
        \|AP_j\|^2
        &\leqslant\|P_{j-1}AP_j\|^2+\|(I-P_{j-1})AP_j\|^2\\
        &\leqslant\|AP_{j-1}\|^2+\eta(A)+\|(I-P_{j-1})AP_j\|^2.
    \end{aligned}
\end{equation*}
Since $(I-P_0)AP_1=AP_1$, the result follows by induction on $k$.
\end{proof}

\begin{proof}[Proof of Theorem~\ref{thm:main}]
For $0\leqslant j\leqslant m$, let $P_j$ be the projection
onto $\ker T^j$, where $T^0=I$. Then
$0=P_0\leqslant P_1\leqslant\cdots\leqslant P_m=I$.
Since $T(\ker T^j)\subseteq\ker T^{j-1}$, we have
$(I-P_{j-1})TP_j=0$ for $1\leqslant j\leqslant m$. Hence
\begin{equation*}
\|(I-P_{j-1})AP_j\|
=\|(I-P_{j-1})(A-T)P_j\|
\leqslant\|A-T\|.
\end{equation*}
Applying Lemma~\ref{lem:chain} with $k=m$ gives the desired
inequality.

To prove the optimality of the two coefficients, let $m\geqslant2$ and set
\begin{equation*}
    T=\sum_{j=1}^{m-1}\sqrt j\,e_{j,j+1},\qquad A_t=T+tI_m\quad(t\geqslant0),
\end{equation*}
where $\{e_{jk}\}_{j,k=1}^m$ are the standard matrix units in $M_m(\mathbb C)$. Then $T^m=0$, $\|A_t-T\|=t$, and
\begin{equation*}
    A_tA_t^*-A_t^*A_t=TT^*-T^*T=\operatorname{diag}(1,\ldots,1,1-m).
\end{equation*}
Thus $\eta(A_t)=1$. 
    
Taking $t=0$, we have $\|A_0\|^2=\|T\|^2=m-1$, which proves the optimality of $m-1$.

Suppose that the coefficient $m$ can be replaced by $c$.
Then $\|A_t\|^2\leqslant ct^2+m-1$.
For $t>0$, let $x_t=e_m+\sqrt{m-1}\,t e_{m-1}$, where $\{e_j\}_{j=1}^m$ is the standard basis of $\mathbb C^m$. 
Since $\|x_t\|^2=1+(m-1)t^2$, we have
\begin{equation*}
    c\geqslant\frac{\|A_tx_t\|^2-(m-1)\|x_t\|^2}{t^2\|x_t\|^2}
    =\frac{m+(m-1)t^2}{1+(m-1)t^2}.
\end{equation*}
Letting $t\to0$, we obtain $c\geqslant m$.
This completes the proof.
\end{proof}

\begin{corollary}\label{cor:herrero}
For every normal matrix $N\in M_d(\mathbb C)$ with $\|N\|=1$,
we have
\begin{equation*}
\operatorname{dist}\bigl(N,\mathcal N(\mathbb C^d)\bigr)
\geqslant\frac1{\sqrt d}.
\end{equation*}
The lower bound is attained when $d=2$. 
\end{corollary}
\begin{proof}
    Since $\eta(N)=0$ and $T^d=0$ for every
    $T\in\mathcal N(\mathbb C^d)$, the inequality follows
    from Theorem~\ref{thm:main} with $m=d$.

    For $d=2$, let
    \begin{equation*}
        N_0=\frac12\begin{pmatrix}1&1\\1&1\end{pmatrix},
        \qquad
        T_0=\begin{pmatrix}0&1\\0&0\end{pmatrix}.
    \end{equation*}
    Then $N_0$ is a rank-one projection, $T_0^2=0$, and
    $\|N_0-T_0\|=1/\sqrt2$. Thus equality holds for $N_0$.
\end{proof}

\section{Self-adjoint matrices}\label{sec:selfadjoint}

We recover Hadwin's limit \cite[Corollary]{Hadwin} from
Theorem~\ref{thm:sa}. In fact, we have
\begin{equation*}
\lim_{m\to\infty}(\ln m)C_m^{\mathrm{sa}}(m)
=\lim_{m\to\infty}(\ln m)C_m^{\mathrm{sa}}
=\frac{\pi}{2}.
\end{equation*}

We first reduce the proof of Theorem~\ref{thm:sa} to a
problem concerning real matrices. Regard $\mathcal K$ as a
real Hilbert space with inner product
$(\xi,\eta)=\operatorname{Re}\langle\xi,\eta\rangle$.
If $A=A^*$, then $\langle Ax,x\rangle$ is real for every
$x\in\mathcal K$ and hence
\begin{equation*}
\|A\|=\sup_{\|x\|=1}|\langle Ax,x\rangle|
=\sup_{\|x\|=1}|(Ax,x)|.
\end{equation*}

Equip $M_m(\mathbb R)$ with the operator norm.
For $B=(b_{jk})\in M_m(\mathbb R)$, define
\begin{equation*}
    \bigl(\Phi_m(B)\bigr)_{jk}=
    \begin{cases}
        b_{jk},&j\geqslant k,\\
        b_{kj},&j<k.
    \end{cases}
\end{equation*}
Thus $\Phi_m$ maps $B$ to the unique real symmetric matrix
with the same lower triangular part as $B$. Clearly, $\Phi_m$ is a bounded linear map, $\Phi_m(I_m)=I_m$, and $\Phi_m(B)-B$ is strictly
upper triangular.

\begin{lemma}\label{lem:real-reduction}
For every integer $m\geqslant1$, we have
\begin{equation*}
    C_m^{\mathrm{sa}}=\|\Phi_m\|^{-1}.
\end{equation*}
Moreover, there exist a real symmetric matrix $A_0$ and a real
strictly upper triangular matrix $T_0$ in $M_m(\mathbb R)$
such that $\|A_0\|=1$ and $\|A_0-T_0\|=C_m^{\mathrm{sa}}$.
\end{lemma}
\begin{proof}
Let $A,T\in\mathcal{B}(\mathcal{K})$ with $A=A^*$, $\|A\|=1$, and $T^m=0$. 
For $1\leqslant j\leqslant m$, let $\mathcal K_j=\ker T^j\ominus\ker T^{j-1}$. Then
\begin{equation*}
    \mathcal{K}=\bigoplus_{j=1}^m\mathcal K_j,\qquad
    T\mathcal K_j\subseteq\ker T^{j-1}
    =\bigoplus_{k<j}\mathcal K_k.
\end{equation*}
    
Let $x\in\mathcal{K}$ be a unit vector and write $x=\sum_{j=1}^m x_j$, where $x_j\in\mathcal K_j$.
Let $\{e_j\}_{j=1}^m$ be the standard basis of $\mathbb R^m$
and define a contraction $V:\mathbb R^m\to \mathcal{K}$ by
\begin{equation*}
    Ve_j=
    \begin{cases}
    \displaystyle\frac{x_j}{\|x_j\|},&x_j\ne0,\\[6pt]
    0,&x_j=0.
    \end{cases}
\end{equation*}
Let $y=\sum_{j=1}^m\|x_j\|e_j$. Then $y$ is a unit vector and $Vy=x$.
    
Let $V^*$ denote the adjoint of $V$ with respect to the real inner products. For $k\geqslant j$, we have $TVe_j\in\ker T^{j-1}$ and $Ve_k\in\mathcal K_k$.
Hence
\begin{equation*}
    (V^*TV)_{kj}=(TVe_j,Ve_k)=0.
\end{equation*}
Thus $V^*TV$ is strictly upper triangular. Since $V^*AV$ is real symmetric, it follows from the definition of $\Phi_m$ that
\begin{equation*}
    V^*AV=\Phi_m\bigl(V^*(A-T)V\bigr).
\end{equation*}
Consequently,
\begin{equation*}
    |(Ax,x)|=|\langle V^*AVy,y\rangle|\leqslant\|V^*AV\|\leqslant\|\Phi_m\|\|A-T\|.
\end{equation*}
It follows that $1\leqslant \|\Phi_m\|\|A-T\|$. Hence 
\begin{equation*}
    C_m^{\mathrm{sa}}\geqslant\|\Phi_m\|^{-1}.
\end{equation*}

\enlargethispage{\baselineskip}
Conversely, choose $B\in M_m(\mathbb R)$ with $\|B\|\leqslant1$ such that $\|\Phi_m(B)\|=\|\Phi_m\|$.
Let
\begin{equation*}
    A_0=\frac{\Phi_m(B)}{\|\Phi_m\|},\qquad
    T_0=\frac{\Phi_m(B)-B}{\|\Phi_m\|}.
\end{equation*}
Then $A_0$ is real symmetric, $\|A_0\|=1$, and $T_0$ is strictly upper triangular with $T_0^m=0$. 
Therefore, extending $A_0$ and $T_0$ by zero to $\mathcal{K}$ gives
\begin{equation*}
    \|\Phi_m\|^{-1}\leqslant C_m^{\mathrm{sa}}\leqslant\|A_0-T_0\|=\frac{\|B\|}{\|\Phi_m\|}\leqslant \|\Phi_m\|^{-1}.
\end{equation*}
This completes the proof.
\end{proof}

For a vector $x$, denote by $x(j)$ its $j$th component.
For $u,v,x\in\mathbb R^m$, we write
$(u\otimes v)x=\langle x,v\rangle u$.

Let $S$ be the shift on $\mathbb R^m$ defined by
$Se_j=e_{j+1}$ for $1\leqslant j<m$ and $Se_m=0$.
Consider its Cayley transform
\begin{equation*}
    L=(I+S)(I-S)^{-1}=I+2\sum_{j=1}^{m-1}S^j.
\end{equation*}
Thus $L$ is a lower triangular matrix with all diagonal
entries equal to $1$ and all entries below the diagonal
equal to $2$.

Let $W$ be the permutation matrix defined by
$We_j=e_{m+1-j}$ for $1\leqslant j\leqslant m$.
Since $WSW=S^*$, we have $WLW=L^*$. Hence $WL$ is
symmetric and $(WL)^2=L^*L$.

The following lemma follows from
Davies and Simon \cite[Theorem~5.2 and (5.16)]{DaviesSimon}.
We include a short proof to make explicit the relation
between the coordinates of the left and right singular
vectors needed in the proof of Theorem~\ref{thm:sa}.

\begin{lemma}\label{lem:singular-vectors}
For $1\leqslant k\leqslant m$, let
$\theta_k=(2k-1)\pi/(2m)$.
Then $L$ admits a real singular value decomposition
\begin{equation*}
    L=\sum_{k=1}^m\cot\frac{\theta_k}{2}\,u_k\otimes v_k,
\end{equation*}
where the left and right singular vectors satisfy
\begin{equation*}
    u_k(j)^2+v_k(j)^2=\frac2m
    \qquad(1\leqslant j,k\leqslant m).
\end{equation*}
\end{lemma}
\begin{proof}
For $1\leqslant k\leqslant m$, define $z_k\in\mathbb C^m$ by
\begin{equation*}
    z_k(j)=e^{i(j-\frac12)\theta_k}\qquad(1\leqslant j\leqslant m).
\end{equation*}
Let
\begin{equation*}
    u_k=\sqrt{\frac2m}\operatorname{Im}z_k,\qquad
    v_k=\sqrt{\frac2m}\operatorname{Re}z_k,\qquad
    c_k=\cot\frac{\theta_k}{2}.
\end{equation*}
Clearly, $u_k(j)^2+v_k(j)^2=2/m$. Since $Wz_k=e^{im\theta_k}\overline{z_k}=(-1)^{k-1}i\overline{z_k}$, we have
\begin{equation*}
    Wu_k=(-1)^{k-1}v_k.
\end{equation*}
Since $W$ is orthogonal, we have $\|u_k\|^2=\|Wu_k\|^2=\|v_k\|^2$. 
Hence
\begin{equation*}
    \|u_k\|^2=\|v_k\|^2
    =\frac12\sum_{j=1}^m(u_k(j)^2+v_k(j)^2)=1.
\end{equation*}

In the notation of Davies and Simon, $M_m=L^*$.
Taking $n=m$ and $\theta=\theta_k/2$ in \cite[(5.16)]{DaviesSimon}, we obtain
\begin{equation*}
    L^*Wv_k=c_kWu_k.
\end{equation*}
Since $L^*W=WL$, it follows that
\begin{equation*}
    Lv_k=c_ku_k,\qquad WLv_k=(-1)^{k-1}c_kv_k.
\end{equation*}
Since $WL$ is symmetric and $c_1>\cdots>c_m>0$,
the vectors $v_1,\ldots,v_m$ are mutually orthogonal.
The orthogonality of $W$ and the identity
$Wu_k=(-1)^{k-1}v_k$ imply that
\begin{equation*}
    \langle u_k,u_\ell\rangle
    =\langle Wu_k,Wu_\ell\rangle
    =(-1)^{k+\ell-2}\langle v_k,v_\ell\rangle
    =\delta_{k\ell}.
\end{equation*}
Thus $\{u_k\}_{k=1}^m$ and $\{v_k\}_{k=1}^m$ are orthonormal bases of $\mathbb R^m$ and
\begin{equation*}
    L=\sum_{k=1}^m Lv_k\otimes v_k
    =\sum_{k=1}^m c_ku_k\otimes v_k.
\end{equation*}
This completes the proof.
\end{proof}
\begin{proof}[Proof of Theorem~\ref{thm:sa}]
    (i) Let $r=\min\{m,d\}$. Since $T^d=0$ for every
    $T\in\mathcal N(\mathbb C^d)$, we have
    $\mathcal N_m(\mathbb C^d)=\mathcal N_r(\mathbb C^d)$.
    We regard each matrix in $M_d(\mathbb C)$ as an operator
    on $\mathcal{K}$ by extending it by zero. It follows that
    \begin{equation*}
        C_m^{\mathrm{sa}}(d)=C_r^{\mathrm{sa}}(d)
        \geqslant C_r^{\mathrm{sa}}.
    \end{equation*}
      Conversely, let $A_0,T_0\in M_r(\mathbb R)$ be as in
    Lemma~\ref{lem:real-reduction}. Extending $A_0$ and $T_0$
    by zero to $\mathbb C^d$, we obtain
    \begin{equation*}
        C_m^{\mathrm{sa}}(d)\leqslant\|A_0-T_0\|
        =C_r^{\mathrm{sa}}.
    \end{equation*}

    (ii) By (i) with $d=m$ and Lemma~\ref{lem:real-reduction}, it suffices to compute $\|\Phi_m\|$. It follows from Lemma~\ref{lem:singular-vectors} that
    \begin{equation*}
        L_{j\ell}=\sum_{k=1}^m c_ku_k(j)v_k(\ell),
        \qquad c_k=\cot\frac{\theta_k}{2}.
    \end{equation*}
\enlargethispage{\baselineskip}
    Let $B=(b_{jk})\in M_m(\mathbb R)$ with $\|B\|\leqslant1$
    and $x\in\mathbb R^m$ be a unit vector. Set
    $D_x=\operatorname{diag}\bigl(x(1),\ldots,x(m)\bigr)$.
       By the definitions of $\Phi_m$ and $L$, we have
    \begin{equation}\label{eq:quadratic}
    \begin{aligned}
        \langle\Phi_m(B)x,x\rangle
        &=\sum_{j=1}^m b_{jj}x(j)^2
        +2\sum_{1\leqslant\ell<j\leqslant m}
        b_{j\ell}x(j)x(\ell)\\
        &=\sum_{j,\ell=1}^m L_{j\ell}b_{j\ell}x(j)x(\ell)=\sum_{k=1}^mc_k\langle BD_xv_k,D_xu_k\rangle.
    \end{aligned}
    \end{equation}
       By the Cauchy--Schwarz inequality and
    Lemma~\ref{lem:singular-vectors}, for each $k$ we have
    \begin{equation*}
        \begin{aligned}
        |\langle BD_xv_k,D_xu_k\rangle|
        &\leqslant\frac12
        \bigl(\|D_xu_k\|^2+\|D_xv_k\|^2\bigr)\\
        &=\frac12\sum_{j=1}^m
        \bigl(u_k(j)^2+v_k(j)^2\bigr)x(j)^2
        =\frac1m.
        \end{aligned}
    \end{equation*}
    Consequently, since $\Phi_m(B)$ is real symmetric, we obtain
    \begin{equation*}
        \|\Phi_m\|
        =\max_{\substack{\|B\|\leqslant1\\ \|x\|=1}}
        |\langle\Phi_m(B)x,x\rangle|
        \leqslant\frac1m\sum_{k=1}^m c_k.
    \end{equation*}
    
    Conversely, let
    \begin{equation*}
        Q=\sum_{k=1}^m u_k\otimes v_k,\qquad
        e=\frac1{\sqrt m}\sum_{j=1}^m e_j.
    \end{equation*}
    Then $Q$ is orthogonal and $Qv_k=u_k$ for every $k$.
    Since $D_e=m^{-1/2}I_m$, it follows from
    \eqref{eq:quadratic} that
    \begin{equation*}
        \|\Phi_m\|\geqslant\|\Phi_m(Q)\|
        \geqslant\langle\Phi_m(Q)e,e\rangle
        =\frac1m\sum_{k=1}^m c_k.
    \end{equation*}
    Thus $\|\Phi_m(Q)\|=\|\Phi_m\|=\frac1m\sum_{k=1}^m c_k$.
    By (i) and Lemma~\ref{lem:real-reduction}, we have
    \begin{equation*}
        C_m^{\mathrm{sa}}(m)=C_m^{\mathrm{sa}}
        =\|\Phi_m\|^{-1}
        =\frac{m}{\displaystyle\sum_{k=1}^m
        \cot\frac{(2k-1)\pi}{4m}}.
    \end{equation*}
    This completes the proof.
\end{proof}

\begin{remark}\label{rem:schur}
For $m\geqslant2$, Mathias
\cite[proof of Theorem~4.5]{Mathias} constructed
a self-adjoint matrix $H\in M_m(\mathbb C)$ and a contraction
$X\in M_m(\mathbb C)$ such that $\|H\|=\gamma_m$ and $H+X$
is strictly upper triangular. Taking $A=H/\gamma_m$ and
$T=(H+X)/\gamma_m$, we obtain
\begin{equation*}
    C_m^{\mathrm{sa}}(m)\leqslant\|A-T\|
    =\frac{\|X\|}{\gamma_m}\leqslant\frac1{\gamma_m}.
\end{equation*}

On the other hand, let $A,T\in M_m(\mathbb C)$ satisfy
$A=A^*$, $\|A\|=1$, and $T^m=0$. Since $\sigma(iT)=\{0\}$,
applying Kahan's inequality to $iT$ gives
\begin{equation*}
    1\leqslant\|A-T\|+\|\operatorname{Re}T\|
    \leqslant\|A-T\|+\gamma_m\|\operatorname{Im}T\|
    \leqslant(1+\gamma_m)\|A-T\|.
\end{equation*}
It follows that $C_m^{\mathrm{sa}}(m)\geqslant1/(1+\gamma_m)$.
Consequently, we obtain
\begin{equation*}
    \gamma_m\leqslant\bigl(C_m^{\mathrm{sa}}(m)\bigr)^{-1}
    \leqslant1+\gamma_m.
\end{equation*}

In fact, we have
$\bigl(C_m^{\mathrm{sa}}(m)\bigr)^{-1}=\gamma_{2m}$.
To see this, let $S_n=(\operatorname{sgn}(k-j))_{j,k=1}^n$ and $\Psi_{S_n}$ be the Schur multiplier $X\mapsto S_n\circ X$ on $M_n(\mathbb C)$ equipped with the operator norm.
By Pokrzywa \cite{Pokrzywa} and Mathias
\cite[Lemma~3.1 and (3.2)]{Mathias}, we have
\begin{equation*}
    \gamma_n=\|\Psi_{S_n}\|
    =\frac2n\sum_{k=1}^{\lfloor n/2\rfloor}
    \cot\frac{(2k-1)\pi}{2n}.
\end{equation*}
Taking $n=2m$ and applying Theorem~\ref{thm:sa}
and Lemma~\ref{lem:real-reduction}, we obtain
\begin{equation*}
    \gamma_{2m}=\|\Psi_{S_{2m}}\|
    =\frac1m\sum_{k=1}^m\cot\frac{(2k-1)\pi}{4m}
    =\|\Phi_m\|
    =\bigl(C_m^{\mathrm{sa}}(m)\bigr)^{-1}.
\end{equation*}
\end{remark}

Finally, we give the extensions of Theorems~\ref{thm:main}
and~\ref{thm:sa} to $C^*$-algebras.
\begin{remark}\label{rem:cstar}
Let $\mathcal{A}$ be a nonzero $C^*$-algebra. Recall that
a nonzero $*$-representation
$\rho:\mathcal{A}\to\mathcal{B}(\mathcal H_\rho)$ is
irreducible if $\rho(\mathcal{A})'=\mathbb C I_\rho$.
Let
\begin{equation*}
    d_{\mathcal A}=\sup\{\dim\mathcal H_\rho:
    \rho\text{ is an irreducible representation of }\mathcal A\}.
\end{equation*}
For each positive integer $m$, set $r=\min\{m,d_{\mathcal A}\}$.

If $A,T\in\mathcal{A}$ and $T^m=0$, then
\begin{equation*}
    \|A\|^2\leqslant r\|A-T\|^2+(r-1)\eta(A).
\end{equation*}
For $r\geqslant2$, the coefficients $r$ and $r-1$
are individually optimal.

Moreover, define
\begin{equation*}
    C_m^{\mathrm{sa}}(\mathcal{A})
    =\inf\bigl\{\|A-T\|:A,T\in\mathcal{A},\,
    A=A^*,\ \|A\|=1,\ T^m=0\bigr\}.
\end{equation*}
Then we have
\begin{equation*}
    C_m^{\mathrm{sa}}(\mathcal{A})
    =C_r^{\mathrm{sa}}
    =\frac{r}{\displaystyle\sum_{k=1}^r
    \cot\frac{(2k-1)\pi}{4r}},
\end{equation*}
and the infimum is attained.
\end{remark}

\section*{Acknowledgments}
The author is deeply grateful to Professor~Rui Shi, the author's Ph.D. advisor, for guidance throughout this work.
The author gratefully acknowledges Dr.~Minghui Ma for
valuable discussions.

\begingroup
\hypersetup{urlcolor=black}

\providecommand{\MRlink}[1]{%
    \href{https://mathscinet.ams.org/mathscinet-getitem?mr=\the\numexpr#1\relax}%
    {\textnormal{MR#1}}}

\endgroup

\end{document}